\documentclass[english,a4paper]{article}
\usepackage[margin=2.5cm]{geometry}
\usepackage[hyphens]{url}
\usepackage[hidelinks]{hyperref}
\usepackage{amsthm,amsfonts,amssymb,amsmath}
\usepackage{graphicx}
\usepackage{paralist}
\usepackage{tikz}

\usetikzlibrary{calc,math}

\newtheorem{theorem}{Theorem}[section]
\newtheorem{proposition}[theorem]{Proposition}
\newtheorem{lemma}[theorem]{Lemma}

\newtheorem{claim}[theorem]{Claim}
\newtheorem{corollary}[theorem]{Corollary}
\newtheorem{definition}[theorem]{Definition}

\theoremstyle{definition}

\numberwithin{equation}{section}
\allowdisplaybreaks

\usepackage{babel}
\usepackage[T1]{fontenc}
\usepackage[utf8]{inputenc}

\newcommand{\eps}{\varepsilon}
\newcommand{\su}{\subseteq}

\title{On hypergraphs with cliques of size $p+1$ among any $kp+1$ vertices}
\author{Marcus Kühn\thanks{Institute for Applied Mathematics, University of Bonn, Germany. Email: {\tt 	marcus.kuehn@uni-bonn.de}. Supported by the Deutsche Forschungsgemeinschaft (DFG, German Research Foundation) under Germany's Excellence Strategy – EXC-2047/2 – 390685813.}\and Lisa Sauermann\thanks{Institute for Applied Mathematics, University of Bonn, Germany. Email: {\tt lsauerma@uni-bonn.de}. Supported by the Deutsche Forschungsgemeinschaft (DFG, German Research Foundation) under the Heisenberg Program (Project No.\ 515036630).}}
\begin{document}
\maketitle

\begin{abstract}
    We improve results of Frankl and of Frankl--Huang--Rödl on the following question: What is the minimum possible number of edges that an $r$-uniform hypergraph on $n$ vertices can have, if among any $kp+1$ vertices there is a clique of size $p+1$? Here $p$ is assumed to be large with respect to $r$ and $k$, and $n$ is assumed to be large with respect to $p$. Under these assumptions we give an exact answer to this problem, which in particular resolves a conjecture of Frankl, Huang and Rödl. We also prove a stability version of our result.
\end{abstract}

\section{Introduction}

How many edges does an $r$-uniform hypergraph on $n$ vertices need to have if one assumes that among any $kp+1$ vertices one can find a clique of size $p+1$? Here, $r$, $k$ and $p$ are given integers, and $n$ is assumed to be large with  respect to $r$, $k$ and $p$.  This question goes back to a paper of Stečkin and Frankl \cite{frankl-stechkin} from 1981, and was also the main focus of the later papers \cite{frankl1984} and \cite{frankl-huang-rodl} (and, furthermore, a more general version of this question was recently studied in \cite{frankl-nie} and \cite{fang-et-al}).

One can easily construct hypergraphs with a clique of size $p+1$ among any $kp+1$ vertices by taking (vertex-disjoint) unions of $k$ large cliques. Then among any $kp+1$ vertices one must have $p+1$ vertices from the same large clique, so in particular $p+1$ vertices forming a clique. In this construction, the number of edges of the hypergraph is minimized by taking the sizes of the $k$ cliques as close to equal as possible. Concretely, to obtain a hypergraph with $n$ vertices, one can take each of these cliques to consist of $\lceil n/k\rceil$ or $\lfloor n/k\rfloor$ vertices (namely, taking $n-k\lfloor n/k\rfloor$ cliques of size $\lceil n/k\rceil$ and $k\cdot (\lfloor n/k\rfloor+1)-n$ cliques of size $\lfloor n/k\rfloor$). This way, one finds an $r$-uniform hypergraph on $n$ vertices with
\begin{equation}\label{eq-expression-number edges}
\Big(n-k\lfloor n/k\rfloor\Big)\cdot \binom{\lceil n/k\rceil}{r}+\Big(k(\lfloor n/k\rfloor+1)-n\Big)\cdot \binom{\lfloor n/k\rfloor}{r}=\sum_{i=0}^{k-1} \binom{\lfloor (n+i)/k\rfloor}{r}
\end{equation}
edges, in which among any $kp+1$ vertices there is a clique of size $p+1$.

Our main result shows that this is indeed the smallest possible number of edges of such a hypergraph, assuming that $p$ is sufficiently large with respect to the other parameters $r$ and $k$ (and $n$ is sufficiently large with respect to $r$, $k$ and $p$).

\begin{theorem}\label{thm:main}
For any integers $r\ge 2$ and $k\ge 2$ and any integer $p$ which is sufficiently large with respect to $r$ and $k$, the following holds for any integer $n$ that is sufficiently large with respect to $p$. For any $r$-uniform hypergraph $H$ on $n$ vertices such that every set of $kp+1$ vertices of $H$ contains a clique of size $p+1$, the number of edges in $H$ is at least as large as \eqref{eq-expression-number edges}. In other words, $H$ has at least as many edges as the $r$-uniform hypergraph on $n$ vertices consisting of $k$ vertex-disjoint cliques of sizes $\lfloor n/k\rfloor$ and $\lceil n/k\rceil$.
\end{theorem}

In this theorem, the assumption that $p$ is sufficiently large with respect to $r$ and $k$ is indeed needed. In fact, without this assumption, even the asymptotic density of such hypergraphs $H$ as $n\to \infty$ can be smaller (see the discussion below).

Let $f_{r,k,p}(n)$ be the minimum possible number of edges of an $r$-uniform hypergraph on $n$ vertices in which every set of $kp+1$ vertices of $H$ contains a clique of size $p+1$. Then Theorem \ref{thm:main} can be rephrased as
\[f_{r,k,p}(n)=\Big(n-k\lfloor n/k\rfloor\Big)\cdot \binom{\lceil n/k\rceil}{r}+\Big(k(\lfloor n/k\rfloor+1)-n\Big)\cdot \binom{\lfloor n/k\rfloor}{r},\]
whenever $r,k\ge 2$, and $p$ is sufficiently large with respect to $r$ and $k$, and $n$ sufficiently large with respect to $r$, $k$ and $p$.

Let
\[\alpha_{r,k,p}=\lim_{n\to \infty} \frac{f_{r,k,p}(n)}{\binom{n}{r}}\]
be the limit, as $n\to \infty$, of the minimum possible density of an $r$-uniform hypergraph on $n$ vertices in which every set of $kp+1$ vertices of $H$ contains a clique of size $p+1$  (it is easy to see that the minimum possible density $f_{r,k,p}(n)/\binom{n}{r}$ of such a hypergraph is monotonously increasing in $n$, and that therefore this limit exists). Then Theorem \ref{thm:main} shows in particular that
\[\alpha_{r,k,p}=k^{-(r-1)}\]
whenever $p$ is sufficiently large with respect to $r$ and $k$. The assumption that $p$ is large is indeed needed here. For example, it turns out that $\alpha_{4,2,3}\le 443/5120 < 1/8=2^{-(4-1)}$ due to a construction of Sidorenko \cite[Proposition 6.1]{sidorenko}, see also \cite[p.8]{frankl-huang-rodl}.

In 1984, Frankl \cite{frankl1984} showed that $\alpha_{3,2,p}\to 1/4$ as $p\to \infty$. In 2021, Frankl, Huang and Rödl \cite{frankl-huang-rodl} generalized this  to higher uniformity and larger $k$, showing that $\alpha_{r,k,p}\to k^{-(r-1)}$ as $p\to \infty$ for any fixed $r,k\ge 2$. They furthermore strengthened Frankl's result to $\alpha_{3,2,p}= 1/4$ whenever $p$ is sufficiently large. They conjectured that analogously one has $\alpha_{r,2,p}=2^{-(r-1)}$ whenever $p$ is sufficiently large with respect to $r$. Note that the $k=2$ case of Theorem~\ref{thm:main} resolves this conjecture.

We furthermore show that the construction discussed above, consisting of $k$ cliques of $k$ vertex-disjoint cliques of sizes $\lfloor n/k\rfloor$ and $\lceil n/k\rceil$ is unique in minimizing the number of edges.

\begin{theorem}\label{thm:exact-example-unique}
For any integers $r\ge 2$ and $k\ge 2$ and any integer $p$ which is sufficiently large with respect to $r$ and $k$, the following holds for all integers $n$ that are sufficiently large with respect to $p$. Let $H$ be an $r$-uniform hypergraph on $n$ vertices with exactly $f_{r,k,p}(n)$ edges such that every set of $kp+1$ vertices of $H$ contains a clique of size $p+1$. Then $H$ is the disjoint union of $k$ vertex-disjoint cliques of sizes $\lfloor n/k\rfloor$ and $\lceil n/k\rceil$ (namely, $n-k\lfloor n/k\rfloor$ cliques of size $\lceil n/k\rceil$ and $k(\lfloor n/k\rfloor+1)-n$ cliques of size $\lfloor n/k\rfloor$).
\end{theorem}

We also prove a corresponding stability result: Assuming as above that $p$ is sufficiently large with respect to $r$ and $k$, and that $n$ is sufficiently large with respect to $r$, $k$ and $p$, the vertex set of any $r$-uniform hypergraph $H$ on $n$ vertices with density only slightly larger than $\alpha_{r,k,p}=k^{-(r-1)}$, in which every set of $kp+1$ vertices of $H$ contains a clique of size $p+1$, can almost be decomposed into cliques.

\begin{theorem}\label{thm:stability}
For any integers $r\ge 2$ and $k\ge 2$ and any $\eps>0$, there exists $\delta>0$ such that the following holds for any integer $p$ which is sufficiently large with respect to $r$ and $k$, and any integer $n$ that is sufficiently large with respect to $p$ and $\eps$. Let $H$ be an $r$-uniform hypergraph on $n$ vertices with at most
\[(k^{-(r-1)}+\delta)\cdot \binom{n}{r}\]
edges such that every set of $kp+1$ vertices of $H$ contains a clique of size $p+1$. Then there is a subset $Y\su V(H)$ of size $|Y|\le \eps n$ such that $V(H)\setminus Y$ can be partitioned into $k$ cliques.
\end{theorem}

\textit{Notation.} Throughout this paper, $r$, $k$, $p$ and $n$ will always be integers (in order to make the formulations of various statements more compact and more easily readable, we will not repeat this assumption).

In an $r$-uniform hypergraph $H$, for a vertex $v\in V(H)$, we denote the degree of $v$ (i.e. the number of edges containing $v$) by $\deg(v)$. For a subset $S\su V(H)$, we write $e(S)$ for the number of edges inside $S$ and $d(S)=e(S)/\binom{|S|}{r}$ for the density in $S$.

\section{Key proposition and main lemmas}

We will derive all of our results from a key proposition, stated as Proposition \ref{prop:main} below. The proof of this proposition in turn relies on several lemmas. In order to state the key proposition and these lemmas, we define the following hypergraph properties. The first of these is simply the property in the assumption of Theorems \ref{thm:main} to \ref{thm:stability} that every set of $kp+1$ vertices of $H$ contains a clique of size $p+1$. We denote this clique property by (C). We also need an approximate version of this property, denoted by (C'). Finally we need a degree bound for our hypergraphs, which we denote by (D).

\begin{definition}\label{def:properties}
Given $r$, $k$ and $p$ and $\nu>0$, we define the following properties for an $r$-uniform hypergraph $H$, where $n$ denotes the number of vertices of $H$.
\begin{compactitem}
\item[\textnormal{(C)}] Every set of $kp+1$ vertices of $H$ contains a clique of size $p+1$.
\item[\textnormal{(D)}] Each vertex $v\in V(H)$ has degree  $\deg(v)\le (1+\nu) k^{-(r-1)}n^{r-1}/(r-1)!$.
\end{compactitem}
Furthermore, given $\mu>0$, we also define the following property for the hypergraph $H$.
\begin{compactitem}
\item[\textnormal{(C')}] Every set of $kp+1$ vertices of $H$ contains a clique of size at least $(1-\lambda)p$.
\end{compactitem}
\end{definition}

Now, we are ready to state our key proposition.

\begin{proposition}\label{prop:main}
For any $r,k\ge 2$, there exists $\nu>0$ such that the following holds whenever $p$ is sufficiently large in terms of $r$ and $k$, and $n$ is sufficiently large in terms of $p$. Let $H$ be an $r$-uniform hypergraph on $n$ vertices satisfying \textnormal{(C)} and \textnormal{(D)} in Definition \ref{def:properties}. Then the vertex set $V(H)$ of $H$ can be partitioned into $k$ cliques.
\end{proposition}

The deduction of Theorems \ref{thm:main} to \ref{thm:stability} from Proposition \ref{prop:main} can be found in Section \ref{sec:deduction}. The proof of Proposition \ref{prop:main} requires three main lemmas, namely Lemmas \ref{lem:1}, \ref{lem:2} and \ref{lem:3} stated below. These three lemmas will be proved in the following three sections, while this section contains the proof of Proposition \ref{prop:main} assuming these lemmas.

The first lemma allows us to find a subset with density close to $1$ consisting of almost $n/k$ vertices, even under slightly weaker assumptions than in Proposition \ref{prop:main}. For inductive reasons, here we only assume the approximate version (C') of the clique condition (C).

\begin{lemma}\label{lem:1}
For any $r,k\ge 2$ and $\eps>0$, there exist $\lambda,\nu>0$ such that the following holds whenever $p$ is sufficiently large in terms of $r$, $k$ and $\eps$. Let $H$ be an $r$-uniform hypergraph on $n\ge kp+1$ vertices satisfying \textnormal{(C')} and \textnormal{(D)} in Definition \ref{def:properties}. Then there is a subset $S\su V(H)$ of size $|S|\ge (\frac{1}{k}-\eps)n$ with density $d(S)\ge 1-\eps$.
\end{lemma}

Having found a set $S\su V(H)$ as in the previous lemma, the next lemma yields a large set in the complement of $S$ (consisting of almost all vertices in the complement of $S$), which satisfies a condition analogous to (C') with $k-1$ instead of $k$. This will allow us to perform induction on $k$.

\begin{lemma}\label{lem:2}
For any $r,k\ge 2$ and $\gamma,\lambda'>0$, there exist $\eps,\lambda,\nu>0$ such that whenever $p\ge r/\lambda^2$ and $n$ is sufficiently large in terms of $r$, $k$, $\gamma$, $\lambda'$ and $p$, the following holds.

Let $H$ be an $r$-uniform hypergraph on $n$ vertices satisfying \textnormal{(C')} and \textnormal{(D)} in Definition \ref{def:properties}. Furthermore, let $S\su V(H)$ be a subset of size $|S|\ge (\frac{1}{k}-\eps)n$ with density $d(S)\ge 1-\eps$. Then there is a subset $W\su V(H)\setminus S$ of size $|W|\ge (\frac{k-1}{k}-\gamma)n$ such that every set of $(k-1)p+1$ vertices in $W$ contains a clique of size at least $(1-\lambda')p$.
\end{lemma}

Note that the conclusion means that the induced hypergraph on $W$ satisfies a condition analogous to (C') with $k-1$ instead of $k$. It is not hard to show that it also automatically satisfies a condition analogous to (D) with $k-1$ instead of $k$, given the original degree bound in (D) and the fact that $|W|\ge (\frac{k-1}{k}-\gamma)n$.

Inductively, we can deduce the following corollary from Lemmas \ref{lem:1} and \ref{lem:2}. This corollary states that under the assumptions (C') and (D), we can  find $k$ disjoint cliques, each consisting of almost $n/k$ vertices.

\begin{corollary}\label{cor:lem-1-and-2}
For any $r\ge 2$ and $k\ge 1$ and $\delta>0$, there exist $\lambda,\nu>0$ such that the following holds whenever $p$ is sufficiently large in terms of $r$, $k$ and $\delta$, and $n$ is sufficiently large in terms of $r$, $k$, $\delta$ and $p$.

Let $H$ be an $r$-uniform hypergraph on $n$ vertices satisfying \textnormal{(C')} and \textnormal{(D)} in Definition \ref{def:properties}. Then there exist disjoint cliques $S_1, \dots,S_k\su V(H)$, each of size at least $(\frac{1}{k}-\delta)n$.
\end{corollary}

We postpone the proof of Corollary \ref{cor:lem-1-and-2} to the end of this section. Now, the final lemma allows us to incorporate the remaining vertices into the cliques obtained in this corollary.

\begin{lemma}\label{lem:3}
For any $r,k\ge 2$, there exist $\nu,\delta>0$ such that whenever $p$ is sufficiently large in terms of $r$ and $k$, and $n$ is sufficiently large in terms of $r$, $k$ and $p$, the following holds.

Let $H$ be an $r$-uniform hypergraph on $n$ vertices satisfying \textnormal{(C)} and \textnormal{(D)} in Definition \ref{def:properties}. Furthermore, assume that $S_1, \dots,S_k\su V(H)$ are disjoint cliques, each of size at least $(\frac{1}{k}-\delta)n$. Then for each vertex $v\in V(H)\setminus (S_1\cup \dots\cup S_k)$, there must be an index $i\in \{1,\dots,k\}$ such that $S_i\cup \{v\}$ is also a clique.
\end{lemma}

Given Corollary \ref{cor:lem-1-and-2} and Lemma \ref{lem:3}, it is easy to deduce Proposition \ref{prop:main}.

\begin{proof}[Proof of Proposition \ref{prop:main}]
Fix $r,k\ge 2$, and let $\nu,\delta>0$ be as in Lemma \ref{lem:3}. Furthermore, assume that $\lambda>0$ and $\nu$ are chosen small enough such that the statement in Corollary \ref{cor:lem-1-and-2} holds (more precisely, define $\lambda$ by applying Corollary \ref{cor:lem-1-and-2} to $r$, $k$ and $\delta$, and make $\nu$ smaller if needed to satisfy the statement, noting that making $\nu$ smaller will not violate the statement in Lemma \ref{lem:3}). Assume that $p$ is sufficiently large in terms of $r$, $k$ and $\delta$ for the statements in Corollary \ref{cor:lem-1-and-2} and Lemma \ref{lem:3} to hold. Assuming that in particular $p\ge r$ and $p\ge k$, assuming that $n$ is sufficiently large with respect to $p$ will now be sufficient in order to ensure that $n$ is large enough for the statements in Corollary \ref{cor:lem-1-and-2} and Lemma \ref{lem:3}.

Let $H$ be an $r$-uniform hypergraph on $n$ vertices satisfying conditions (C) and (D). Noting that condition (C) clearly implies condition (C'), by Corollary \ref{cor:lem-1-and-2} there exist disjoint cliques $S_1, \dots,S_k\su V(H)$, each of size at least $(\frac{1}{k}-\delta)n$. Now, by Lemma \ref{lem:3}, each remaining vertex can be added to one of these cliques (forming a larger clique). Applying this repeatedly, we find a partition of $V(H)$ into $k$ cliques.
\end{proof}

We finish this section by deducing Corollary \ref{cor:lem-1-and-2} from Lemmas \ref{lem:1} and \ref{lem:2}.

\begin{proof}[Proof of Corollary \ref{cor:lem-1-and-2}]
We prove the statement by induction on $k$.

First, let us consider the case $k=1$. In this case, let us take $\lambda=1/(2r)$, and assume that $p>4r$. Now, assume that $H$ is an $r$-uniform hypergraph on $n$ vertices such that every set of $p+1$ vertices of $H$ contains a clique of size at least $(1-\lambda)p$ (this is condition (C'); condition (D) is not needed in the case $k=1$). Then there cannot be a collection $\{Z_1,\dots,Z_{\lfloor p/r\rfloor}\}$ of $\lfloor p/r\rfloor$ disjoint size-$r$ subsets of $V(H)$ which are not edges of $H$. Indeed, otherwise we could take $Z_1\cup \dots \cup Z_{\lfloor p/r\rfloor}$ together with $p+1-\lfloor p/r\rfloor\cdot r$ arbitrary other vertices to obtain a set of $p+1$ vertices, among which every clique has size at most $p+1-\lfloor p/r\rfloor\le (1-\frac{1}{r})p+2<(1-\frac{1}{2r})p=(1-\lambda)p$ (since every such clique would need to omit at least one vertex from each of $Z_1,\dots,Z_{\lfloor p/r\rfloor}$), which is a contradiction. Thus, letting $\{Z_1,\dots,Z_m\}$ be a maximal collection  of disjoint size-$r$ subsets of $V(H)$ which are not edges of $H$, we have $m<\lfloor p/r\rfloor\le p/r$. Now, by maximality of $\{Z_1,\dots,Z_m\}$, the set $S_1=V(H)\setminus (Z_1\cup \dots \cup Z_{m})$ must be a clique and we have $|S_1|\ge n-m\cdot r\ge n-p\ge (1-\delta)n$ (by the assumption that $n$ is sufficiently large with respect to $\delta$ and $p$).

Let us now assume that $k\ge 2$, and that we already proved the statement in Corollary \ref{cor:lem-1-and-2} with $k-1$ instead of $k$. This means that for any $\delta'>0$, there are $\lambda',\nu' >0$ such that for any $r$-uniform hypergraph $H$ on $n'$ vertices (with $n'$ sufficiently large) where every set of $(k-1)p+1$ vertices of $H$ contains a clique of size at least $(1-\lambda')p$, and each vertex has degree at most $(1+\nu')(k-1)^{-(r-1)}(n')^{r-1}/(r-1)!$, we can find $k-1$ disjoint cliques of size at least $(\frac{1}{k-1}-\frac{1}{2}\delta')n'$ (here, we applied the statement with $\frac{1}{2}\delta'$ instead of $\delta$). Combining this with Lemma \ref{lem:2} yields the following.

\begin{claim}\label{claim:proof-of-corollary}
For any $\delta'>0$, there are $\eps',\lambda,\nu >0$ such that whenever $H$ is an $r$-uniform hypergraph satisfying \textnormal{(C')} and \textnormal{(D)} and $S\su V(H)$ is a subset of size $|S|\ge (\frac{1}{k}-\eps')n$ with density $d(S)\ge 1-\eps'$, then $V(H)\setminus S$ contains $k-1$ disjoint cliques of size at least $(\frac{1}{k}-\delta')n$.
\end{claim}

\begin{proof}
Define $\gamma=\min(\frac{1}{2}\delta',\frac{1}{4r}\nu')$, and choose $\eps',\lambda,\nu >0$ as in Lemma \ref{lem:2} (replacing $\eps$ there by $\eps'$). Making $\nu>0$ smaller if needed, we can ensure that $1+\nu<(1+\nu')(1-\frac{k}{k-1}\gamma)^{r-1}$ (note that making $\nu$ smaller will not violate the statement of Lemma \ref{lem:2}). Now, for a hypergraph $H$ and $S\su V(H)$ as in the claim statement, by Lemma \ref{lem:2} there is a subset $W\su V(H)\setminus S$ of size $|W|\ge (\frac{k-1}{k}-\gamma)n$ such that every set of $(k-1)p+1$ vertices in $W$ contains a clique of size at least $(1-\lambda')p$. Writing $n'=|W|\ge (\frac{k-1}{k}-\gamma)n$, we can also observe from (D) that every vertex in the induced hypergraph $H[W]$ has degree at most $(1+\nu)k^{-(r-1)}n^{r-1}/(r-1)!\le (1+\nu')(k-1)^{-(r-1)}(n')^{r-1}/(r-1)!$. Thus, by our induction hypothesis, the $r$-uniform hypergraph $H[W]$ contains $k-1$ disjoint cliques of size at least $(\frac{1}{k-1}-\frac{1}{2}\delta')n'\ge (\frac{1}{k}-\delta')n$. So in $V(H)\setminus S$, we can indeed find $k-1$ disjoint cliques of size at least $(\frac{1}{k}-\delta')n$.    
\end{proof}

Now, fix $\delta>0$ as in the desired statement in Corollary \ref{cor:lem-1-and-2}. Then by Claim \ref{claim:proof-of-corollary} we can find $\delta',\lambda,\nu >0$ such that whenever $H$ is an $r$-uniform hypergraph satisfying (C') and (D) and $S\su V(H)$ is a subset of size $|S|\ge (\frac{1}{k}-\delta')n$ with density $d(S)\ge 1-\delta'$, then $V(H)\setminus S$ contains $k-1$ disjoint cliques of size at least $(\frac{1}{k}-\delta)n$. By making $\delta'>0$ smaller if needed, we may assume $\delta'<\delta$. We can also make $\lambda,\nu >0$ smaller such that, applying Claim \ref{claim:proof-of-corollary} again, we can furthermore find $\eps>0$ such that whenever $H$ is an $r$-uniform hypergraph satisfying (C') and (D) and $S\su V(H)$ is a subset of size $|S|\ge (\frac{1}{k}-\eps)n$ with density $d(S)\ge 1-\eps$, then $V(H)\setminus S$ contains $k-1$ disjoint cliques of size at least $(\frac{1}{k}-\delta')n$. Making $\lambda,\nu >0$ even smaller if needed, we can also assume that the statement in Lemma \ref{lem:1} holds for this value of $\eps>0$.

Now, let $H$ be an $r$-uniform hypergraph as in Corollary \ref{cor:lem-1-and-2}. Then by Lemma \ref{lem:1} there is a subset $S\su V(H)$ of size $|S|\ge (\frac{1}{k}-\eps)n$ with density $d(S)\ge 1-\eps$. Now, by the choice of $\eps>0$, the set $V(H)\setminus S$ contains a clique $S_1$ of size at least $(\frac{1}{k}-\delta')n$ (in fact, it even contains $k-1$ disjoint such cliques). Then we have $d(S_1)=1\ge 1-\delta'$ and $|S_1|\ge (\frac{1}{k}-\delta')n$, and so by the choice of $\delta'>0$, the set $V(H)\setminus S_1$ contains $k-1$ disjoint cliques $S_2,\dots,S_k\su V(H)\setminus S_1$ of size at least $(\frac{1}{k}-\delta)n$. Now, $S_1,\dots,S_k\su V(H)$ are disjoint cliques of size at least $(\frac{1}{k}-\delta)n$.
\end{proof}

In the next three sections, we prove Lemmas \ref{lem:1}, \ref{lem:2} and \ref{lem:3}.

\section{Proof of Lemma \ref{lem:1}}

Our proof of Lemma \ref{lem:1} proceeds via a double-counting argument to find a vertex $v_0$ that is contained in many cliques of size $r(r-1)+1$. We describe the vertex set of each of these cliques as the union of $r$ different edges through $v_0$, forming a star-shaped picture like in Figure~\ref{fig:star}. In fact, for most such stars centered at $v_0$, the vertex set will form a clique. This will allow us to obtain our desired set $S$ as the set of those vertices that appear in a lot edges together with $v_0$.

\begin{proof}[Proof of Lemma \ref{lem:1}] 
Fix $r,k\ge 2$. Note that if the statement in the lemma holds for some value of $\eps$, then it automatically also holds for all larger values. Thus, we may assume that $0<\eps<1/(4k)$ is sufficiently small with respect to $r$ such that $(1-k\eps)^{(r-1)r}< 1-\eps(r-1)r$ (note that as functions of $\eps$, at $\eps=0$ both sides of this inequality have value $1$ but the derivative of the left-hand side is $-k(r-1)r$, while the derivative of the right-hand side is $-(r-1)r$). Now, let $\mu>0$ be chosen such that 
\begin{equation}\label{eq:choice-mu}
(1-k\eps)^{(r-1)r}<1-\mu-(1+\mu)\eps(r-1)r
\end{equation}
and such that $\mu<k^{-2r}\eps^{r+1}/4$. Next, choose an integer $\ell$ which is divisible by $r$ such that $k^{-3r/\ell}\ge 1-\mu$. Finally, let $\lambda,\nu>0$ be chosen such that $(1-2\lambda)^{(r-1)\ell+1}>1/k$ and $(1+\nu)^{r}<1+\mu$.

Let us assume that $p$ is sufficiently large such that $p>(r-1)\ell/\lambda$ and $p\ge 2r^2\ell^2$ and $p\ge \eps^{-r}k^{r(r-1)+1}r^4$. Let $H$ be an $r$-uniform hypergraph on $n\ge kp+1$ vertices satisfying  conditions (C') and (D) (then we also have $n\ge 2r^2\ell^2$ and $n\ge \eps^{-r}k^{r(r-1)+1}r^4\ge 2\eps^{-r}k^{r(r-1)}r^4$).

\begin{claim}\label{claim:number-shiny-stars}
A uniformly random sequence $(v_0,\dots,v_{(r-1)\ell})$ of $(r-1)\ell+1$ distinct vertices of $H$ forms a clique with probability at least $k^{-(r-1)\ell-2}$.
\end{claim}
\begin{proof}
We can sample the random sequence $(v_0,\dots,v_{(r-1)\ell})$ by first considering a uniformly random subset $U\su V(H)$ of size $kp+1$, and then choosing a uniformly random sequence $(v_0,\dots,v_{(r-1)\ell})$ of distinct vertices in $U$. 

Let us now condition on any fixed outcome of $U$. By condition (C'), the set $U$ contains a clique of size at least $(1-\lambda)p$. The probability that all of the vertices $v_0,\dots,v_{(r-1)\ell}$ are chosen from this clique is at least
\begin{align*}
\frac{(1-\lambda)p}{kp+1}\cdot \frac{(1-\lambda)p-1}{kp}\dotsm \frac{(1-\lambda)p-(r-1)\ell}{kp-(r-1)\ell}&\ge \Big(\frac{(1-\lambda)p-(r-1)\ell}{kp}\Big)^{(r-1)\ell+1}\\
&\ge \Big(\frac{(1-2\lambda)p}{kp}\Big)^{(r-1)\ell+1}\ge k^{-(r-1)\ell-2}
\end{align*}
(here, we used our assumptions $p>(r-1)\ell/\lambda$ and $(1-2\lambda)^{(r-1)\ell+1}>1/k$). Whenever this happens, $\{v_0,\dots,v_{(r-1)\ell}\}$ is clearly a clique. Thus, the total probability for $v_0,\dots,v_{(r-1)\ell}$ to form a clique is also at least $k^{-(r-1)\ell-2}$.
\end{proof}

For a positive integer $t$, let us say that a \emph{$t$-star} in $H$ is a vertex $v_0\in V(H)$ together with a list of $t$ different $(r-1)$-tuples $(v_1^{(i)},v_2^{(i)},\dots,v_{r-1}^{(i)})\in V(H)^{r-1}$ for $i=1,\dots,t$ such that the $(r-1)t+1$ vertices $v_0$ and $v_j^{(i)}$ for $j=1,\dots,r-1$ and $i=1,\dots,t$ are all distinct and we have $\{v_0,v_1^{(i)},v_2^{(i)},\dots,v_{r-1}^{(i)}\}\in E(H)$ for all $i=1,\dots,t$. We say that $v_0$ is the \emph{center} of this $t$-star. Furthermore, we say that such a $t$-star is \emph{shiny} if the $(r-1)t+1$ vertices $v_0$ and $v_j^{(i)}$ for $j=1,\dots,r-1$ and $i=1,\dots,t$ together form a clique in $H$ (of size $(r-1)t+1$). See Figure~\ref{fig:star} for an illustration.

\begin{figure}
    \centering
    \includegraphics{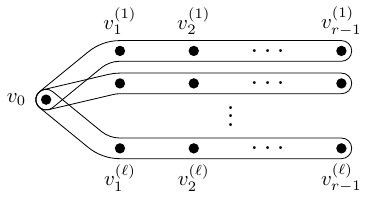}
    \caption{An~$\ell$-star.}
    \label{fig:star}
\end{figure}

Note that whenever we choose $(r-1)\ell+1$ distinct vertices $v_0$ and $v_j^{(i)}$ for $j=1,\dots,r-1$ and $i=1,\dots,\ell$, such that together these $(r-1)\ell+1$ vertices form a clique, then we  automatically have a shiny $\ell$-star formed by $v_0$ and $(v_1^{(i)},v_2^{(i)},\dots,v_{r-1}^{(i)})$ for $i=1,\dots,\ell$. Thus, by Claim \ref{claim:number-shiny-stars}, the total number of shiny $\ell$-stars is at least
\[k^{-(r-1)\ell-2}\cdot n(n-1)\dotsm(n-(r-1)\ell)\ge k^{-(r-1)\ell-3}\cdot n^{(r-1)\ell+1}.\]
Here, we used that $n(n-1)\dotsm(n-(r-1)\ell)/n^{(r-1)\ell+1}\ge (1-r\ell/n)^{(r-1)\ell+1}\ge 1-r^2\ell^2/n\ge 1/2\ge 1/k$ (by Bernoulli's inequality).

Thus, there must be a vertex $v_0\in V(H)$, which appears as the center of at least $k^{-(r-1)\ell-3}\cdot n^{(r-1)\ell}$ shiny $\ell$-stars in $H$. Note that every shiny $\ell$-star with center $v_0$ can be broken up into $\ell/r$ shiny $r$-stars with center $v_0$. More precisely, if $v_0$ together with $(v_1^{(i)},v_2^{(i)},\dots,v_{r-1}^{(i)})$ for $i=1,\dots,\ell$ forms a shiny $\ell$-star, then we can obtain $\ell/r$ shiny $r$-stars by first taking $v_0$ with $(v_1^{(i)},v_2^{(i)},\dots,v_{r-1}^{(i)})$ for $i=1,\dots,r$, then taking $v_0$ with $(v_1^{(i)},v_2^{(i)},\dots,v_{r-1}^{(i)})$ for $i=r+1,\dots,2r$, and so on until at the end we have $v_0$ with $(v_1^{(i)},v_2^{(i)},\dots,v_{r-1}^{(i)})$ for $i=\ell-r+1,\dots,\ell$ (recall that $\ell$ is divisible by $r$). These $\ell/r$ shiny $r$-stars with center $v_0$ together fully determine the original $\ell$-star with center $v_0$. Since there are at least $k^{-(r-1)\ell-3}\cdot n^{(r-1)\ell}$ shiny $\ell$-stars with center $v_0$, the number of shiny $r$-stars with center $v_0$ must be at least
\[\sqrt[\ell/r]{k^{-(r-1)\ell-3}\cdot n^{(r-1)\ell}}=k^{-(r-1)r-3r/\ell}\cdot n^{(r-1)r}\ge (1-\mu)\cdot k^{-(r-1)r}\cdot n^{(r-1)r},\]
where the final inequality holds by the choice of $\ell$.

On the other hand, the total number of $r$-stars with center $v_0$ is at most $((r-1)! \deg(v_0))^r$. Indeed, for an $r$-star formed by $v_0$ and  $(v_1^{(i)},v_2^{(i)},\dots,v_{r-1}^{(i)})$ for $i=1,\dots,r$, there are at most $(r-1)! \deg(v_0)$ choices for each $(r-1)$-tuple $(v_1^{(i)},v_2^{(i)},\dots,v_{r-1}^{(i)})$, since $\{v_0,v_1^{(i)},v_2^{(i)},\dots,v_{r-1}^{(i)}\}$ needs to be an edge of $H$. Recalling condition (D), this means that the total number of $r$-stars with center $v_0$ is at most $((1+\nu)\cdot k^{-(r-1)}\cdot n^{r-1})^r\le (1+\mu)\cdot k^{-(r-1)r}\cdot n^{(r-1)r}$ (by the choice of $\nu$). In particular, there can be at most $2\mu\cdot k^{-(r-1)r}\cdot n^{(r-1)r}$ different $r$-stars with center $v_0$ which are not shiny.

Now, let $S\su V(H)\setminus \{v_0\}$ be the set of all vertices $w\in V(H)\setminus \{v_0\}$ such that there are at least $\eps\cdot k^{-(r-1)}\cdot n^{r-2}/(r-2)!$ edges in $H$ containing both $v_0$ and $w$. In other words, $S$ is the set of those vertices $w$, such that there are at least $\eps\cdot k^{-(r-1)}\cdot n^{r-2}$ different $(r-2)$-tuples $(v_2,\dots,v_{r-1})\in V(H)^{r-2}$ with $\{v_0,w,v_2,\dots,v_{r-1}\}\in E(H)$.

\begin{claim}\label{claim:bound-non-edges-S}
There are at most $\eps\cdot k^{-2r} \cdot n^{r}$ different $r$-tuples $(w^{(1)},\dots,w^{(r)})\in S^r$ consisting of distinct vertices $w^{(1)},\dots,w^{(r)}\in S$ such that $\{w^{(1)},\dots,w^{(r)}\}\not\in E(H)$.
\end{claim}
\begin{proof}
For each such tuple $(w^{(1)},\dots,w^{(r)})\in S^r$, we have at least $(\eps\cdot k^{-(r-1)}\cdot n^{r-2})^r=\eps^r\cdot k^{-(r-1)r}\cdot n^{(r-2)r}$ choices for vertices $v_j^{(i)}\in V(H)$ for $j=2,\dots,r-1$ and $i=1,\dots,r$ such that $\{v_0,w^{(i)},v_2^{(i)},\dots,v_{r-1}^{(i)}\}\in E(H)$ for $i=1,\dots,r$. For at most $r^4n^{(r-2)r-1}\le (\eps^r/2)\cdot k^{-(r-1)r}\cdot n^{(r-2)r}$ of these choices the vertices $v_0,w^{(1)},\dots,w^{(r)}$ and $v_j^{(i)}$ for $j=2,\dots,r-1$ and $i=1,\dots,r$ fail to be distinct. Whenever these vertices are distinct, we obtain an $r$-star with center $v_0$ and the $(r-1)$-tuples $(w^{(i)},v_2^{(i)},\dots,v_{r-1}^{(i)})$ for $i=1,\dots,r$. Thus, for each tuple $(w^{(1)},\dots,w^{(r)})$ as in the claim statement, there are at least $(\eps^r/2)\cdot k^{-(r-1)r}\cdot n^{(r-2)r}$ different $r$-stars consisting of center $v_0$ and $(r-1)$-tuples of the form $(w^{(i)},v_2^{(i)},\dots,v_{r-1}^{(i)})$ for $i=1,\dots,r$. Due to $\{w^{(1)},\dots,w^{(r)}\}\not\in E(H)$ these $r$-stars are all not shiny. Recalling that in total there are at most $2\mu\cdot k^{-(r-1)r}\cdot n^{(r-1)r}$ different $r$-stars with center $v_0$ which are not shiny, the number of tuples $(w^{(1)},\dots,w^{(r)})$  as in the claim statement can indeed be at most
\[\frac{2\mu\cdot k^{-(r-1)r}\cdot n^{(r-1)r}}{(\eps^r/2)\cdot k^{-(r-1)r}\cdot n^{(r-2)r}}=\frac{4\mu}{\eps^r}\cdot n^r\le \frac{k^{-2r}\eps^{r+1}}{\eps^r}\cdot n^r=\eps\cdot k^{-2r} \cdot n^{r}.\qedhere\]
\end{proof}

Claim \ref{claim:bound-non-edges-S} will give us a lower bound for the density $d(S)$. But first we show that $S$ has the desired size.

\begin{claim}\label{claim:size-S}
We have $|S|\ge (\frac{1}{k}-\eps)n$.
\end{claim}
\begin{proof}For each $j\in\{1,\dots,r-1\}$ and $h\in \{1,\dots,r\}$ the number of $r$-stars consisting of center $v_0$ and $(v_1^{(i)},v_2^{(i)},\dots,v_{r-1}^{(i)})$ for $i=1,\dots,r$ such that $v_j^{(h)}\not \in S$ is at most
\begin{align*}
n\cdot \eps\cdot k^{-(r-1)}\cdot n^{r-2}\cdot ((r-1)! \deg(v_0))^{r-1}&\le n\cdot \eps\cdot k^{-(r-1)}\cdot n^{r-2}\cdot ((1+\nu)k^{-(r-1)}n^{r-1})^{r-1}\\
&\le (1+\mu)\cdot \eps\cdot k^{-(r-1)r}\cdot n^{(r-1)r}
\end{align*}
(here, we again used that $\deg(v_0)\le (1+\nu) k^{-(r-1)} n^{r-1}/(r-1)!$ by condition (D), and $(1+\nu)^r<1+\mu$). Indeed, there are at most $n$ options for choosing $v_j^{(h)}\not \in S$, and for each of these options there are at most $\eps\cdot k^{-(r-1)}\cdot n^{r-2}$ choices for the remaining vertices in the $(r-1)$-tuple $(v_1^{(h)},v_2^{(h)},\dots,v_{r-1}^{(h)})$ (since these remaining $r-2$ vertices need to form an edge with $v_0$ and $v_j^{(h)}\not \in S$). Furthermore for each $i\in \{1,\dots,r\}\setminus\{h\}$, there are at most $(r-1)! \deg(v_0)$ choices for $(v_1^{(i)},v_2^{(i)},\dots,v_{r-1}^{(i)})$.

Thus, the total number of $r$-stars consisting of center $v_0$ and $(v_1^{(i)},v_2^{(i)},\dots,v_{r-1}^{(i)})$ for $i=1,\dots,r$ such that we have $v_j^{(h)}\not \in S$ for some $j\in\{1,\dots,r-1\}$ and $h\in \{1,\dots,r\}$  is at most $(r-1)r\cdot (1+\mu)\eps\cdot k^{-(r-1)r}n^{(r-1)r}$. Recalling that in total there are at least $(1-\mu)\cdot k^{-(r-1)r}n^{(r-1)r}$ different $r$-stars with center $v_0$ (in fact, this lower bound even holds for the number of shiny $r$-stars with center $v_0$), there must be at least $(1-\mu-(1+\mu)\eps(r-1)r)\cdot k^{-(r-1)r}n^{(r-1)r}$ different $r$-stars with center $v_0$ such that $v_j^{(i)}\in S$ for all $i=1,\dots,r$ and $j=1,\dots,r-1$. On the other hand, the total number of possibilities to choose $v_j^{(i)}\in S$ for  $i=1,\dots,r$ and $j=1,\dots,r-1$ is clearly at most $|S|^{(r-1)r}$. Using \eqref{eq:choice-mu}, this shows
\[|S|^{(r-1)r}\ge (1-\mu-(1+\mu)\eps(r-1)r)\cdot k^{-(r-1)r}n^{(r-1)r}\ge (1-k\eps)^{(r-1)r}\cdot k^{-(r-1)r}n^{(r-1)r}=\Big(\frac{1}{k}-\eps\Big)^{(r-1)r}n^{(r-1)r},\]
and hence $|S|\ge (\frac{1}{k}-\eps)n$, as desired.
\end{proof}

It remains to show $d(S)\ge 1-\eps$. Note that by Claim \ref{claim:size-S} we have $|S|-r\ge (\frac{1}{k}-\eps)n-r\ge n/(2k)\ge n/k^2$. So, by Claim \ref{claim:bound-non-edges-S}, the number of $r$-sets in $S$ not forming an edge in $H$ is at most
\[\frac{\eps\cdot k^{-2r} \cdot n^{r}}{r!}=\eps \cdot \frac{(n/k^2)^{r}}{r!}\le \eps \cdot \frac{|S|\cdot (|S|-1)\dotsm (|S|-r+1)}{r!}=\eps\cdot \binom{|S|}{r},\]
since each such $r$-set leads to $r!$ tuples $(w^{(1)},\dots,w^{(r)})$ as in  Claim \ref{claim:bound-non-edges-S}. Thus, $d(S)\ge 1-\eps$, as desired.
\end{proof}

\section{Proof of Lemma \ref{lem:2}}

Our proof strategy for Lemma \ref{lem:2} is as follows. We first find a subset $U$ of slightly less than $(1-\lambda)p$ vertices in our given set $S$, such that there are only few edges consisting of $r-1$ vertices in $U$ and one vertex outside $S$ (this is possible by condition (D), since the set $S$ has very large density and size almost $n/k$). Then most vertices outside $S$ are only contained in few edges of this form. So we let $W\su V(H)\setminus S$ be the set of vertices outside $S$ forming edges with only few $(r-1)$-tuples in $U$. Now, when taking any set of at least $(k-1+\lambda)p+2$ vertices in $W$ together with the roughly $(1-\lambda)p$ vertices in $U$, we need to be able to find a clique of size $(1-\lambda)p$, by condition (C'). It turns out that this clique can only have few vertices in $U$, so it must have most of its vertices in $W$. This allows us to show that among any $(k-1)p+1$ vertices in $W$ we have a clique of size $(1-\lambda')p$.

\begin{proof}[Proof of Lemma \ref{lem:2}]
Fix $r,k\ge 2$ and $\gamma, \lambda'>0$ (with $\gamma,\lambda'<1$). Let $\lambda=\lambda'/4>0$ and let $\eps>0$ be chosen such that $\eps<\gamma\lambda^{r-1}/(8(r-1)!)$ and $\eps<1/(40kr)$, and also define $\nu=\eps$. Note that we have 
\begin{equation}\label{eq:parameters-lem-2}
(1-2\eps)(1+2k\eps)\ge (1-k\eps)(1+2k\eps)=1+k\eps-2k^2\eps^2>1+\frac{1}{2}k\eps\ge 1+\eps,
\end{equation}
since $\eps<1/(4k)$. Also note that $(1+2k\eps)^{r-2}\le \exp(2k\eps r)\le \exp(1/20)\le 4/3$.

As in the lemma statement, let $p\ge r/\lambda^2$, let $H$ be an $r$-uniform hypergraph on $n$ vertices satisfying  conditions (C') and (D), with $n$ sufficiently large in terms of $r$, $k$, $\gamma$, $\lambda'$ and $p$, and let $S\su V(H)$ be a vertex subset of size $|S|\ge (\frac{1}{k}-\eps)n$ with density $d(S)\ge 1-\eps$.

Note that by condition (D), the sum of the degrees of all vertices in $S$ is
\begin{equation}\label{eq:degree-sum-lemma-2}
\sum_{v\in S}\deg(v)\le |S|\cdot (1+\nu) \cdot k^{-(r-1)}\cdot \frac{n^{r-1}}{(r-1)!}=\frac{1}{(r-1)!}\cdot (1+\eps)\cdot |S|\cdot (n/k)^{r-1}.
\end{equation}
On the other hand, since $d(S)\ge 1-\eps$, the set $S$ contains at least
\[(1-\eps)\cdot \binom{|S|}{r}\ge \frac{1}{r!}\cdot (1-\eps)\cdot (|S|-r)^r\ge \frac{1}{r!}\cdot (1-2\eps)\cdot |S|^r\]
edges (here, we used that $|S|\ge (\frac{1}{k}-\eps)n$ and that $n$ is sufficiently large with respect to $r$, $k$, $\gamma$, and $\lambda'$). Each of these edges contributes $r$ to the degree sum in \eqref{eq:degree-sum-lemma-2}. Thus, we obtain  $(1-2\eps)|S|^r\le |S|\cdot (1+\eps) \cdot (n/k)^{r-1}$ and hence
$|S|^{r-1}\le (1-2\eps)^{-1}(1+\eps) \cdot (n/k)^{r-1}\le (1+2k\eps)\cdot (n/k)^{r-1}\le (1+2k\eps)^{r-1} \cdot (n/k)^{r-1}$ by \eqref{eq:parameters-lem-2}, meaning that $|S|\le (\frac{1}{k}+2\eps)n$. Hence we obtain $|V(H)\setminus S|=n-|S|\ge (\frac{k-1}{k}-2\eps)n$.

Recall that the edges inside $S$ (i.e. the edges $e\in E(H)$ with $|e\cap S|=r$) contribute at least
\[r\cdot \frac{1}{r!}\cdot (1-2\eps)\cdot |S|^r \ge \frac{1}{(r-1)!}\cdot (1-k\eps)^{r}\cdot |S|\cdot (n/k)^{r-1}\ge \frac{1}{(r-1)!}\cdot (1-kr\eps) \cdot |S|\cdot (n/k)^{r-1}\]
to the degree sum in \eqref{eq:degree-sum-lemma-2} (here, we used that $|S|\ge (\frac{1}{k}-\eps)n=(1-k\eps)n/k$ for the first inequality sign, and Bernoulli's inequality for the second inequality sign). Thus, the number of edges $e\in E(H)$ with $1\le |e\cap S|\le r-1$ can be at most
\[\frac{1}{(r-1)!}\cdot (1+\eps)\cdot |S|\cdot (n/k)^{r-1}-\frac{1}{(r-1)!}\cdot (1-kr\eps) \cdot |S|\cdot (n/k)^{r-1}=\frac{kr\eps+\eps}{(r-1)!}\cdot |S|\cdot (n/k)^{r-1}
\le 3k\eps\cdot |S|\cdot (n/k)^{r-1}.\]
Now, let $E^*\su E(H)$ be the set of edges $e\in E(H)$ with $|e\cap S|= r-1$. Then in particular we have (using that $n/k\le (1-k\eps)^{-1}|S|<(1+2k\eps)|S|$ by \eqref{eq:parameters-lem-2}, and $(1+2k\eps)^{r-2}\le 4/3$)
\[|E^*|\le  3k\eps\cdot |S|\cdot (n/k)^{r-1}\le 3k\eps\cdot |S|\cdot ((1+2k\eps)|S|)^{r-2}\cdot (n/k)\le 4\eps\cdot |S|^{r-1}\cdot n.\]

Now, let $q$ be the unique integer satisfying $(1-\lambda)p-1\le q<(1-\lambda)p$.

\begin{claim}\label{claim:existence-U-lem-2}
There is a subset $U\su S$ of size $|U|=q$ such that the number of edges $e\in E^*$ with $e\cap S\su U$ is at most $4\eps\cdot q^{r-1}\cdot n$.
\end{claim}
\begin{proof}
Consider a uniformly random subset  $U\su S$ of size $q$. Every edge $e\in E^*$ satisfies $|e\cap S|=r-1$, and therefore we have $e\cap S\su U$ with probability
\[\frac{\binom{|S|-r+1}{q-r+1}}{\binom{|S|}{q}}=\frac{q}{|S|}\cdot \frac{q-1}{|S|-1}\dotsm \frac{q-r+2}{|S|-r+2}\le \frac{q^{r-1}}{|S|^{r-1}}.\]
Thus, the expected number of edges $e\in E^*$ with $e\cap S\su U$ is at most $(q^{r-1}/|S|^{r-1})\cdot |E^*|\le 4\eps\cdot q^{r-1}\cdot n$. In particular, there exists an outcome for $U$ where this number is at most $4\eps\cdot q^{r-1}\cdot n$.
\end{proof}

Let us fix a subset $U\su S$ as in Claim \ref{claim:existence-U-lem-2}, and let $E^*_U\su E^*$ be the set of edges $e\in E^*$ with $e\cap S\su U$. Then we have $|E^*_U|\le 4\eps\cdot q^{r-1}\cdot n$. Also note that $E^*_U$ is precisely the set of edges $e\in E$ which consist of $r-1$ vertices in $U$ and one vertex in $V(H)\setminus S$.

Since every edge in $E^*_U$ only contains one vertex in $V(H)\setminus S$, there can be at most
\[\frac{|E^*_U|}{\binom{\lfloor \lambda p\rfloor}{r-1}}\le \frac{4\eps\cdot q^{r-1}\cdot n}{(\lambda q)^{r-1}/(r-1)!}=4(r-1)!\cdot \lambda^{-(r-1)}\cdot \eps \cdot n\le \frac{\gamma}{2}\cdot n\]
vertices in $V(H)\setminus S$ that are contained in at least $\binom{\lfloor \lambda p\rfloor}{r-1}$ edges in $E^*_U$ (observing that we have $ \binom{\lfloor \lambda p\rfloor}{r-1}\ge (\lfloor \lambda p\rfloor-r+2)^{r-1}/(r-1)!\ge (\lambda q)^{r-1}/(r-1)!$ as $\lfloor \lambda p\rfloor-r+2\ge \lambda p-r\ge \lambda p-\lambda^2 p> \lambda q$).

Let $W\su V(H)\setminus S$ be the set of vertices $w\in V(H)\setminus S$ that are contained in less than $\binom{\lfloor\lambda p\rfloor}{r-1}$ edges in $E^*_U$. Then we have $|W|\ge |V(H)\setminus S|-\frac{1}{2}\gamma\cdot n\ge (\frac{k-1}{k}-2\eps-\frac{1}{2}\gamma)\cdot n\ge  (\frac{k-1}{k}-\gamma)\cdot n$.

\begin{claim}\label{claim:property-W-lem-2}
Any set of at least $(k-1+\lambda)p+2$ vertices in $W$ contains a clique of size at least $(1-2\lambda)p$. 
\end{claim}
\begin{proof}
Let $T\su W$ be a subset of size $|T|\ge (k-1+\lambda)p+2$. Then $U\cup T\su V(H)$ has size
\[|U\cup T|=|T|+|U|\ge (k-1+\lambda)p+2+q\ge (k-1+\lambda)p+2+(1-\lambda)p-1= kp+1,\] and must therefore contain a clique of size at least $(1-\lambda)p$ by condition (C'). Since $|U|=q<(1-\lambda)p$, this clique must contain at least one vertex $w\in T\su W$. But since $w$ is contained in at most $\binom{\lfloor \lambda p\rfloor}{r-1}$ edges in $E^*_U$, this clique can have at most $\lfloor \lambda p\rfloor$ vertices in $U$ (indeed, if this clique had at least $\lfloor \lambda p\rfloor+1$ vertices in $U$, then any choice of $r-1$ of these vertices together with $w$ would form an edge in $E^*_U$, so $w$ would be contained in at least $\binom{\lfloor \lambda p\rfloor+1}{r-1}$ edges in $E^*_U$). Hence the clique must have at least $(1-\lambda)p-\lfloor \lambda p\rfloor\ge (1-2\lambda)p$ vertices in $T$, and so in particular $T$ contains a clique of size at least $(1-2\lambda)p$.
\end{proof}

Now, Claim \ref{claim:property-W-lem-2} implies that any set of $(k-1)p+1$ vertices in $W$ must contain a clique of size at least $(1-2\lambda)p-\lceil \lambda p\rceil-1\ge (1-4\lambda)p= (1-\lambda')p$ (indeed, adding $\lceil \lambda p\rceil +1$ further vertices in $W$ yields a set of at least $(k-1+\lambda)p+2$ vertices in $W$, to which one can apply  Claim \ref{claim:property-W-lem-2}). Thus, we have indeed found a subset $W\su V(H)\setminus S$ with the desired properties.\end{proof}

\section{Proof of Lemma \ref{lem:3}}

The proof of Lemma \ref{lem:3} is somewhat similar to the proof of Lemma \ref{lem:2}. Consider disjoint cliques $S_1,\dots,S_k$ of size almost $n/k$, and a vertex $v\not\in S_1\cup \dots\cup S_k$. By condition (D), there are at most roughly $k^{-(r-1)}n^{r-1}/(r-1)!$ edges containing $v$. Thus, there can be at most one index $j\in \{1,\dots,n\}$ such that $v$ forms an edge with at least $\frac{2}{3}k^{-(r-1)}n^{r-1}/(r-1)!$ different $(r-1)$-sets of vertices in $S_j$. Thus, we may assume that for $i=2,\dots,k$, in the set $S_i\cup \{v\}$ there are at most $\frac{2}{3}k^{-(r-1)}n^{r-1}/(r-1)!$ edges containing $v$. Now, assuming for contradiction that $v$ does not form a clique with $S_1$, we can consider $v$ together with vertices $v_1,\dots,v_{r-1}\in S_1$ such that $\{v,v_1,\dots,v_{r-1}\}$ is not an edge. We now choose $p+1-r$ further vertices in $S_1$ randomly, so that together with $v_1,\dots,v_{r-1}$ in total we have chosen a set $U_1$ of $p$ vertices from $S_1$. We furthermore randomly choose sets $U_2\su S_2,\dots,U_k\su S_k$ of size $|U_2|=\dots=|U_k|=p$. We then show that with high probability, for distinct $i,j\in \{1,\dots,k\}$, no vertex in $U_i$ forms clique together with at least $\eta p$ vertices in $U_j$ (for some small parameter $\eta>0$). We furthermore show that with high probability, for $j=2,\dots,k$, the vertex $v$ does not form a clique together with at least $p-p/(10r)$ vertices in $U_j$. This then yields a contradiction to condition (C), since among the $kp+1$ vertices in the set $\{v\}\cup U_1\cup\dots\cup U_{k}$, there cannot be a clique of size $p+1$.

\begin{proof}[Proof of Lemma \ref{lem:3}]
Fix $r,k\ge 2$, define $\eta=1/(20kr)$ and $\tau=\eta^{r-1}/(6r)^{r-1}$, and let $\delta=\nu=\tau/(40kr)$.

As in the lemma statement, let $p$ be sufficiently large in terms of $r$ and $k$ (such that in particular $p>40kr^2=2r/\eta$), let $H$ be an $r$-uniform hypergraph on $n$ vertices satisfying  conditions (C) and (D) in Proposition \ref{prop:main}, with $n$ sufficiently large in terms of $r$, $k$ and $p$, and let $S_1,\dots, S_k\su V(H)$ be disjoint cliques of size at least $(\frac{1}{k}-\delta)n$. Finally, let $v\in V(H)\setminus (S_1\cup \dots\cup S_k)$.

By condition (D), we have $\deg(v)\le (1+\nu)k^{-(r-1)}n^{r-1}/(r-1)!< \frac{4}{3}k^{-(r-1)}n^{r-1}/(r-1)!$. Thus, there can be at most one index $i\in \{1,\dots,k\}$ such that the number of $(r-1)$-sets in $S_i$ forming an edge with $v$ is at least $\frac{2}{3}k^{-(r-1)}n^{r-1}/(r-1)!$. We may therefore assume without loss of generality that for each $i=2,\dots,k$, there are at most
\begin{equation}\label{eq-edges-out-of-v}
\frac{2}{3}k^{-(r-1)}\frac{n^{r-1}}{(r-1)!}
\end{equation}
different $(r-1)$-sets in $S_i$ forming an edge with $v$.

Now, assume for contradiction that $S_1\cup \{v\}$ is not a clique. In other words, this means that there are distinct vertices $v_1,\dots,v_{r-1}\in S_1$ such that $\{v,v_1,\dots,v_{r-1}\}$ is not an edge of $H$.

For each $i=1,\dots,k$, since $S_i$ is a clique, every vertex in $S_i$ occurs in
\[\binom{|S_i|}{r-1}\ge  \frac{1}{(r-1)!}\cdot (|S_i|-r)^{r-1}\ge \frac{1}{(r-1)!}\cdot (1-2k\delta)^{r-1} \cdot (n/k)^{r-1}\ge \frac{1}{(r-1)!}\cdot (1-2kr\delta) \cdot (n/k)^{r-1}\]
edges that are fully contained in $S_i$ (in the second step using that $|S_i|-r\ge (\frac{1}{k}-\delta)n-r\ge  (\frac{1}{k}-2\delta)n=(1-2k\delta)\cdot (n/k)$ by the assumption that $n$ is sufficiently large with respect to $r$ and $k$, and using Bernoulli's inequality in the last step). By condition (D), this implies that every vertex in $S_i$ occurs in at most
\begin{equation}\label{eq:edges-out-of-S1}
(1+\nu)\cdot k^{-(r-1)}\cdot \frac{n^{r-1}}{(r-1)!}-\frac{1}{(r-1)!}\cdot (1-2kr\delta) \cdot (n/k)^{r-1}=\frac{2kr\delta+\nu}{(r-1)!}\cdot (n/k)^{r-1}\le \tau \cdot (n/k)^{r-1}
\end{equation}
edges that are not fully contained in $S_i$.

\begin{claim}\label{claim-lem3-first-claim}
Let $j\in \{1,\dots,k\}$, and consider a vertex $w\in S_1\cup\dots\cup S_{k}$ with $w\not\in S_j$. Then for a uniformly random subset $U\su S_j$ of size $|U|=p$, the probability that $w$ forms a clique with at least $\eta p$ vertices in $U$ is at most $1/(2k^2p)$.
\end{claim}

\begin{proof}
Let $X$ denote the number of edges of $H$ consisting of $w$ and $r-1$ vertices in $U$. If $w$ forms a clique with at least $\eta p$ vertices in $U$, then we must have
\[X\ge \binom{\lceil \eta p\rceil}{r-1}\ge \frac{(\lceil\eta p\rceil-r+1)^{r-1}}{(r-1)!}\ge \frac{(\eta p/2)^{r-1}}{(r-1)!}> \frac{\eta^{r-1}}{(2r)^{r-1}}p^{r-1}\ge 3\tau p^{r-1}.\]
Thus, it suffices to show that
\begin{equation}\label{eq:claim-1-lem3-to-show}
\mathbb{P}[X>3\tau p^{r-1}]\le \frac{1}{2k^2p}.
\end{equation}
First, recall from \eqref{eq:edges-out-of-S1} that there are at most $\tau \cdot (n/k)^{r-1}$ edges of $H$ consisting of $w$ and $r-1$ vertices in $S_j$. For each such edge, the probability that its $r-1$ vertices in $S_j$ all belong to $U$ is
\[\frac{\binom{|S_j|-r+1}{p-r+1}}{\binom{|S_j|}{p}}=\frac{p}{|S_j|}\cdot \frac{p-1}{|S_j|-1}\dotsm \frac{p-r+2}{|S_j|-r+2}\le \bigg(\frac{p}{|S_j|}\bigg)^{r-1}\le 2\cdot \frac{p^{r-1}}{(n/k)^{r-1}}\]
(using in the last step that $|S_j|\ge (\frac{1}{k}-\delta)n=(1-k\delta)(n/k)$ and hence $|S_j|^{r-1}\ge (1-k\delta)^{r-1}(n/k)^{r-1}\ge (1-kr\delta) \cdot (n/k)^{r-1}\ge \frac{1}{2} (n/k)^{r-1}$ by Bernoulli's inequality). Thus, we obtain
\begin{equation}\label{eq:lem3-expectation-X}
    \mathbb{E}[X]\le \tau \cdot (n/k)^{r-1}\cdot 2\cdot \frac{p^{r-1}}{(n/k)^{r-1}}=2\tau p^{r-1}.
\end{equation}
We will use Azuma's inequality to show that $X$ is tightly concentrated around its expectation. To this end, let us sample $U$ by taking a uniformly random sequence $u_1,\dots,u_p$ of $p$ distinct vertices in $S_j$, and setting $U=\{u_1,\dots,u_p\}$. Note that changing exactly one of the vertices $u_1,\dots,u_p$ changes the value of $X$ by at most $p^{r-2}$. Thus, the step-wise exposure martingale $X_0,X_1,\dots,X_p$ given by $X_h=\mathbb{E}[X\mid u_1,\dots,u_h]$ has differences bounded by $p^{r-2}$, i.e. $|X_h-X_{h-1}|\le p^{r-2}$ always holds\footnote{To establish $|X_h-X_{h-1}|\le p^{r-2}$, consider any fixed outcomes for $u_1,\dots,u_{h-1}\in S_j$. It suffices to check that conditional on these outcomes, as well as on either $u_h=u'_h$ or $u_h=u''_h$ for two different vertices $u'_h, u''_h\in S_j\setminus\{u_1,\dots,u_{h-1}\}$, the expectation for $X$ differs by at most $p^{r-2}$ for $u'_h$ and $u''_h$. Observe that there is a coupling of all outcomes of $u_1,\dots,u_p$ satisfying $u_h=u'_h$ with all outcomes satisfying $u_h=u'_h$, such that $U=\{u_1,\dots,u_p\}$ differs in at most one vertex (this coupling is given by replacing $u'_h$ and $u''_h$ with each other if only one of them appears among $u_1,\dots,u_p$, and by switching the positions of $u'_h$ and $u''_h$ if both appear). Thus, under this coupling, $X$ differs by at most $p^{r-2}$, and therefore the expectation of $X$ differs by at most $p^{r-2}$.} for all $h=1,\dots,p$. Noting that $X_p=X$ and $X_0=\mathbb{E}[X]\le 2\tau p^{r-1}$ by \eqref{eq:lem3-expectation-X}, from Azuma's inequality (see e.g. \cite[Theorem 7.2.1]{alon-spencer}) we can conclude
\[\mathbb{P}[X>3\tau p^{r-1}]\le \exp\Big(-\frac{(\tau p^{r-1})^2}{2\cdot p\cdot (p^{r-2})^2}\Big)=\exp\Big(-\frac{\tau^2 p}{2}\Big)\le \frac{1}{2k^2p}\]
(using the assumption that $p$ is sufficiently large with respect to $r$ and $k$). This shows \eqref{eq:claim-1-lem3-to-show}, as desired.\end{proof}

\begin{claim}\label{claim-lem3-second-claim}
Let $j\in \{2,\dots,k\}$. Then for a uniformly random subset $U\su S_j$ of size $|U|=p$, the probability that $v$ forms a clique with at least $p-p/(10r)$ vertices in $U$ is at most $1/(2k^2p)$.
\end{claim}

\begin{proof}
Let $q=\lceil p/(10r)\rceil$. We sample $U$ by first taking a uniformly random collection $\{Y_1,\dots,Y_{8q}\}$ of disjoint subsets of $S_j$ of size $r-1$ each, and then taking $U$ to be $Y_1\cup \dots \cup Y_{8q}$ together with $p-8q(r-1)>0$ further vertices chosen uniformly at random in $S_j\setminus (Y_1\cup \dots \cup Y_{8q})$. Whenever $v$ forms a clique with at least $p-p/(10r)$ vertices in $U$, then this clique must contain all but at most $p/(10r)\le q$ of the vertices in $Y_1\cup \dots \cup Y_{8q}$. In particular, the clique must contain $Y_h$ for at at least $7q$ indices $h\in \{1,\dots,8q\}$, and so we must have $Y_h\cup\{v\}\in E(H)$ for at least $7q$ indices $h\in \{1,\dots,8q\}$. Thus, it suffices to show
\begin{equation}\label{eq:to-show-claim-X}
\mathbb{P}\big[Y_h\cup \{v\}\in E(H)\text{ for at least }7q\text{ indices }h\in \{1,\dots,8q\}\big]\le \frac{1}{2k^2p}.
\end{equation}

By \eqref{eq-edges-out-of-v} there are at most $\frac{2}{3}k^{-(r-1)}n^{r-1}/(r-1)!=\frac{2}{3}(n/k)^{r-1}/(r-1)!$ different $(r-1)$-sets in $S_j$ that form an edge with $v$. Let us imagine that the random sets $Y_1,\dots,Y_{8q}$ are chosen one by one, where for each $h=1,\dots,8q$, we take $Y_i$ to be a uniformly random subset of $S_j\setminus (Y_1\cup\dots\cup Y_{h-1})$ of size $r-1$. Conditioning an any fixed outcomes of $Y_1,\dots,Y_{h-1}$, the probability of having $Y_h\cup \{v\}\in E(H)$ is at most
\[\frac{\frac{2}{3}(n/k)^{r-1}/(r-1)!}{\binom{|S_j\setminus (Y_1\cup\dots\cup Y_{h-1})|}{r-1}}\le \frac{2}{3}\cdot \Big(\frac{n/k}{|S_j|-p}\Big)^{r-1}\le \frac{2}{3}\cdot \Big(\frac{20r}{20r-1}\Big)^{r-1}=\frac{2}{3}\cdot \Big(1+\frac{1}{20r-1}\Big)^{r-1}< \frac{2}{3}e^{1/20}<\frac{3}{4},\]
as $|S_j\setminus (Y_1\cup\dots\cup Y_{h-1})|-r+2\ge |S_j|-h(r-1)\ge |S_j|-p\ge (\frac{1}{k}-\delta)n-p\ge (1-2k\delta)(n/k)\ge (1-\frac{1}{20r})(n/k)$ using $|S_j|\ge (\frac{1}{k}-\delta)n$ and the assumption that $n$ is sufficiently large with respect to $r$, $k$ and $p$. Thus, the number of indices $h\in \{1,\dots,8q\}$ with $Y_h\cup \{v\}\in E(H)$ is stochastically dominated by a $\operatorname{Bin}(8q,3/4)$-distributed binomial random variable. In particular, by a Chernoff bound (see e.g.\ \cite[Theorem A.1.4]{alon-spencer}) we have
\[\mathbb{P}[Y_h\cup \{v\}\in E(H)\text{ for at least }7q\text{ indices }i\in \{1,\dots,8q\}]\le e^{-2q^2/(8q)}=e^{-q/4}\le e^{-p/(40r)}\le \frac{1}{2k^2p},\]
using the assumption that $p$ is sufficiently large with respect to $r$ and $k$. This proves \eqref{eq:to-show-claim-X}.
\end{proof}

\begin{corollary}\label{coro-lem3-construction-Ui}
    There exist vertex sets $U_1,\dots,U_k$ with $|U_1|=\dots=|U_k|=p$ and $U_i\su S_i$ for $i=1,\dots,k$, such that $v_1,\dots,v_{r-1}\in U_1$ and the following conditions hold.
\begin{compactitem}
\item[\textnormal{(i)}] For distinct $i,j\in \{1,\dots,k\}$, there is no clique in $H$ consisting of a vertex in $U_i$ and at least $2\eta p$ vertices in $U_j$.
\item[\textnormal{(ii)}] For $j=2,\dots,k$, there is no clique in $H$ consisting of the vertex $v$ and at least $p-p/(10r)$ vertices in $U_j$.
\end{compactitem}
\end{corollary}
\begin{proof}
First, for $i=2,\dots,k$, let us independently choose a uniformly random subset $U_i\su S_i$ of size $|U_i|=p$. Finally, let $U_1'\su S_1$ be a uniformly random subset of size $|U'_i|=p$, and let $U_1\su U_1'\cup \{v_1,\dots,v_{r-1}\}$ be a uniformly random subset of size $|U_1|=p$ containing $v_1,\dots,v_{r-1}$ (in other words, $U_1$ is formed from $U_1'\cup \{v_1,\dots,v_{r-1}\}$ by deleting vertices chosen randomly among $U_1'\setminus \{v_1,\dots,v_{r-1}\}$ until we reach size exactly $p$). It suffices to show that with positive probability both of the conditions (i) and (ii) hold.

First, observe that by Claim \ref{claim-lem3-second-claim}, for each $j=2,\dots,k$, the statement in condition (ii) fails with probability at most $1/(2k^2p)$. Thus, the total probability that condition (ii) fails is at most $(k-1)\cdot 1/(2k^2p)\le 1/(2kp)$.

Now, we claim that for any distinct $i,j\in \{1,\dots,k\}$, the probability that the statement in condition (i) fails is at most $1/(2k^2)$. To prove this, let us condition on any fixed outcome of $U_i$. If $j\ne 1$, then $U_j$ is a uniformly random subset of $S_j$ of size $p$, so by Claim \ref{claim-lem3-first-claim}, for each of the $p$ vertices in $U_i$, the probability of forming a clique with at least $\eta p$ vertices in the random set $U_j$ is at most $1/(2k^2p)$. Thus, the probability that there exists a clique consisting of a vertex in $U_i$ and at least $\eta p$ vertices in $U_j$ is at most $p\cdot 1/(2k^2p)=1/(2k^2)$ (and hence the same is true for the probability that there exists a clique consisting of a vertex in $U_i$ and at least $2\eta p$ vertices in $U_j$).

It remains to consider the case $j=1$. Whenever there exists a clique in $H$ consisting of a vertex in $U_i$ and at least $2\eta p$ vertices in $U_1\su U_1'\cup \{v_1,\dots,v_{r-1}\}$, then at least $2\eta p-(r-1)\ge \eta p$ of these vertices in $U_1$ must belong to $U_1'$. In  particular, there must be a vertex in $U_i$ forming a clique with at least $2\eta p$ vertices in $U'_1$. Still conditioning on any fixed outcome of $U_i$, for each of the $p$ vertices in $U_i$, the probability of forming a clique with at least $\eta p$ vertices in the random set $U'_1$ is at most $1/(2k^2p)$ by Claim \ref{claim-lem3-first-claim}. Thus, the probability that there exists a clique consisting of a vertex in $U_i$ and at least $\eta p$ vertices in $U'_1$ is at most $p\cdot 1/(2k^2p)=1/(2k^2)$. Consequently, the probability that there exists a clique consisting of a vertex in $U_i$ and at least $2\eta p$ vertices in $U_1$ is also at most $1/(2k^2)$.

So we have indeed proved that for any distinct $i,j\in \{1,\dots,k\}$ the statement in condition (i) fails with probability most $1/(2k^2)$. Therefore the total probability of (i) failing is at most $k^2\cdot 1/(2k^2)=1/2$.

All in all, with probability at least $1-1/2-1/(2kp)>0$ both conditions (i) and (ii) hold.
\end{proof}

Now, from Corollary \ref{coro-lem3-construction-Ui} we can easily obtain our desired contradiction. From the corollary, we obtain vertex sets $U_1,\dots,U_k$ with $|U_1|=\dots=|U_k|=p$ and $U_i\su S_i$ for $i=1,\dots,k$, such that $v_1,\dots,v_{r-1}\in U_1$ and conditions (i) and (ii) are satisfied. Now, $\{v\}\cup U_1\cup\dots\cup U_{k}$ is a set of $kp+1$ vertices in $H$, so by condition (C) there must be a clique $Q\su \{v\}\cup U_1\cup\dots\cup U_{k}$ of size $|Q|=p+1$. Recall that $\{v,v_1,\dots,v_{r-1}\}$ is not an edge of $H$ (by the choice of $v_1,\dots,v_{r-1}$), so $\{v\}\cup U_1$ is not a clique. Therefore this clique $Q$ must contain at least one vertex in $U_j$ for some $j\in \{2,\dots,k\}$. By condition (i), this implies that $Q$ can contain at most $2\eta p$ vertices in $U_i$ for each $i\in \{1,\dots,k\}\setminus \{j\}$. Thus, the total number of vertices in $Q\setminus U_j$ can be at most $(k-1)\cdot 2\eta p +1\le 2k\eta p\le p/(10r)$, and consequently $Q$ must contain at least $p-p/(10r)\ge p/2\ge 2\eta p$ vertices in $U_j$. But then, applying condition (i) again, the clique $Q$ cannot contain any vertex in $U_i$ for any $i\in \{1,\dots,k\}\setminus \{j\}$. Furthermore, by condition (ii), the clique $Q$ cannot contain the vertex $v$. All in all, we obtain $Q\su U_j$, implying $|Q|\le |U_j|=p$, in contradiction to $|Q|=p+1$.
\end{proof}

\section{Deduction of main results}\label{sec:deduction}

In this section, we deduce  Theorems \ref{thm:main} to \ref{thm:stability} from Proposition \ref{prop:main}. Recall that $f_{r,k,p}(n)$ denotes the minimum possible number of edges of an $r$-uniform hypergraph on $n$ vertices in which every set of $kp+1$ vertices of $H$ contains a clique of size $p+1$.

In order to prove Theorem \ref{thm:main}, our goal is to show that $f_{r,k,p}(n)$ is at least as large as the expression in \eqref{eq-expression-number edges}, whenever $p$ is sufficiently large with respect to $r$ and $k$, and $n$ is sufficiently large with respect to $r$, $k$ and $p$. For ease of notation, we define
\[g_{r,k,p}(n)=\Big(n-k\lfloor n/k\rfloor\Big)\cdot \binom{\lceil n/k\rceil}{r}+\Big(k(\lfloor n/k\rfloor+1)-n\Big)\cdot \binom{\lfloor n/k\rfloor}{r}\]
to be the expression in \eqref{eq-expression-number edges}; this is the number of edges in an $r$-uniform hypergraph on $n$ vertices consisting of $k$ vertex-disjoint cliques of sizes $\lceil n/k\rceil$ and $\lfloor n/k\rfloor$. In this hypergraph, among any $kp+1$ vertices, there is a clique of size $p+1$, and so we clearly have $f_{r,k,p}(n)\le g_{r,k,p}(n)$.

Furthermore, in this hypergraph, when deleting one of the vertices in one of the cliques of size $\lceil n/k\rceil$, one precisely obtains the corresponding hypergraph with $n-1$ vertices instead of $n$. Thus, we have 
\begin{equation}\label{eq:difference-g-values}
 g_{r,k,p}(n)-g_{r,k,p}(n-1)
=\binom{\lceil n/k\rceil}{r}-\binom{\lceil n/k\rceil-1}{r}=\binom{\lceil n/k\rceil-1}{r-1}
\end{equation}
Also note that whenever $n$ is divisible by $k$, the definition of $g_{r,k,p}(n)$ simplifies to $g_{r,k,p}(n)=k\cdot \binom{ n/k}{r}$, so we have $f_{r,k,p}(n)\le k\cdot \binom{ n/k}{r}$ in this case. 

To prove Theorem \ref{thm:main}, our goal is now to show that $f_{r,k,p}(n)= g_{r,k,p}(n)$, whenever $p$ is sufficiently large with respect to $r$ and $k$, and $n$ is sufficiently large with respect to $r$, $k$ and $p$. 

We first deduce the following corollary from Proposition \ref{prop:main}.

\begin{corollary}\label{cor:proposition-main}
Let $r,k\ge 2$, let $p$ be sufficiently large in terms of $r$ and $k$, and let $n$ be sufficiently large in terms of $r$, $k$ and $p$. If $f_{r,k,p}(n)-f_{r,k,p}(n-1)\le k^{-(r-1)}n^{r-1}/(r-1)!$, then $f_{r,k,p}(n)=g_{r,k,p}(n)$.
\end{corollary}
\begin{proof}
Assume that $r$, $k$, $p$ and $n$ are such that the statement in Proposition \ref{prop:main} holds (for some $\nu>0$). Let $H$ be an $r$-uniform hypergraph on $n$ vertices with $f_{r,k,p}(n)$ edges satisfying the condition that every set of $kp+1$ vertices of $H$ contains a clique of size $p+1$ (i.e. satisfying condition (C) in Definition~\ref{def:properties}). Whenever we delete a vertex from $H$, the resulting hypergraph on $n-1$ vertices still satisfies this condition and must therefore have at least $f_{r,k,p}(n-1)$ edges. Thus, every vertex in $H$ has degree at most $f_{r,k,p}(n)-f_{r,k,p}(n-1)\le k^{-(r-1)}n^{r-1}/(r-1)!$, and therefore $H$ satisfies condition (D) in Definition~\ref{def:properties}. So by Proposition \ref{prop:main}, the vertex set $V(H)$ can be partitioned into $k$ cliques of sizes $n_1,\dots,n_k$ (with $n_1+\dots+n_k=n$). Hence the number edges of $H$ is
\[f_{r,k,p}(n)\ge \binom{n_1}{r}+\dots+\binom{n_k}{r}\ge g_{r,k,p}(n)\]
(by convexity, under the constraint $n_1+\dots+n_k=n$, the sum $\binom{n_1}{r}+\dots+\binom{n_k}{r}$ is minimized whenever $n_1,\dots,n_k$ are as close as possible together, i.e. when they are all equal to $\lceil n/k\rceil$ or $\lfloor n/k\rfloor$). Since we also have $f_{r,k,p}(n)\le g_{r,k,p}(n)$, the desired equation follows.
\end{proof}

Now, we are ready to prove Theorem \ref{thm:main}.

\begin{proof}[Proof of Theorem \ref{thm:main}]
Fix $r,k\ge 2$ and assume that $p$ is sufficiently large with respect to $r$ and $k$ such that the statement in Corollary \ref{cor:proposition-main} holds whenever $n\ge n'_0$ (for some $n'_0>1$ depending on $p$).

\begin{claim}\label{claim:existence-n-0} There is some $n_0\ge n'_0$ such that $f_{r,k,p}(n_0)-f_{r,k,p}(n_0-1)\le k^{-(r-1)}n_0^{r-1}/(r-1)!$
\end{claim}
\begin{proof}
Suppose for contradiction that $f_{r,k,p}(m)-f_{r,k,p}(m-1)\ge k^{-(r-1)}m^{r-1}/(r-1)!\ge k^{-(r-1)}\binom{m}{r-1}$ for all $m\ge n'_0$. Then we have
\[f_{r,k,p}(n)\ge \sum_{m=n'_0}^{n}(f_{r,k,p}(m)-f_{r,k,p}(m-1))\ge \sum_{m=n'_0}^{n}k^{-(r-1)}\binom{m}{r-1}=k^{-(r-1)}\left(\binom{n}{r}-\binom{n'_0}{r}\right)\]
for all $n> n'_0$. Thus, for all $n>n'_0$ which are divisible by $k$, using $f_{r,k,p}(n)\le k\cdot \binom{ n/k}{r}$, we can conclude
\[\binom{n}{r}\le k^{r-1}\cdot f_{r,k,p}(n)+ \binom{n'_0}{r}\le k^{r}\cdot \binom{n/k}{r}+\binom{n'_0}{r}.\]
Multiplying by $r!$, we obtain
\[n(n-1)\dotsm(n-r+1)\le n(n-k)(n-2k)\dotsm(n-(r-1)k)+r!\cdot \binom{n'_0}{r},\]
which is clearly a contradiction when $n$ is sufficiently large in terms of $n'_0$.
\end{proof}

Now, let $n_0\ge n'_0$ be as in Claim \ref{claim:existence-n-0}. Then by Corollary \ref{cor:proposition-main} we have $f_{r,k,p}(n_0)=g_{r,k,p}(n_0)$.

We can now deduce by induction that the desired equation $f_{r,k,p}(n)=g_{r,k,p}(n)$ holds for all $n\ge n_0$. Indeed, assuming that $n\ge n_0\ge n'_0$ and $f_{r,k,p}(n-1)=g_{r,k,p}(n-1)$, then by $f_{r,k,p}(n)\le g_{r,k,p}(n)$ and \eqref{eq:difference-g-values} we have
\[f_{r,k,p}(n)-f_{r,k,p}(n-1)\le g_{r,k,p}(n)-g_{r,k,p}(n-1)
=\binom{\lceil n/k\rceil-1}{r-1}\le \frac{(n/k)^{r-1}}{(r-1)!}= k^{-(r-1)}\cdot \frac{n^{r-1}}{(r-1)!}.\]
Thus, by Corollary \ref{cor:proposition-main} we can deduce $f_{r,k,p}(n)=g_{r,k,p}(n)$.
\end{proof}

Next, we prove Theorem \ref{thm:exact-example-unique}.

\begin{proof}[Proof of Theorem \ref{thm:exact-example-unique}] We may assume that $p$ is sufficiently large with respect to $k$ and $r$ and $n$ is sufficiently large with respect to $p$ such that the statement in Theorem \ref{thm:main} holds for $n$ and $n-1$. In other words, this means that $f_{r,k,p}(n)=g_{r,k,p}(n)$ and $f_{r,k,p}(n-1)=g_{r,k,p}(n-1)$ and hence by \eqref{eq:difference-g-values} we have
\[f_{r,k,p}(n)-f_{r,k,p}(n-1)=\binom{\lceil n/k\rceil-1}{r-1}\le \frac{(n/k)^{r-1}}{(r-1)!}=k^{-(r-1)}\cdot \frac{n^{r-1}}{(r-1)!}.\]
Let $H$ be an $r$-uniform hypergraph on $n$ vertices with exactly $f_{r,k,p}(n)$ edges such that every set of $kp+1$ vertices of $H$ contains a clique of size $p+1$. This means that $H$ satisfies (C) in Definition~\ref{def:properties}. Whenever we delete a vertex from $H$, the resulting hypergraph on $n-1$ vertices still satisfies the condition that every set of $kp+1$ vertices of $H$ contains a clique of size $p+1$. Thus, the resulting hypergraph must have at least $f_{r,k,p}(n-1)$ edges, and so every vertex in $H$ can have degree at most $f_{r,k,p}(n)-f_{r,k,p}(n-1)\le k^{-(r-1)}n^{r-1}/(r-1)!$. Thus, the hypergraph $H$ also satisfies (D) in Definition \ref{def:properties}. Hence, by Proposition \ref{prop:main}, the vertex set $V(H)$ of $H$ can be partitioned into $k$ cliques, say of sizes $n_1,\dots,n_k$ (with $n_1+\dots+n_k=n$). Thus, the total number of edges of $H$ is at least $\binom{n_1}{r}+\dots+\binom{n_k}{r}$, so we obtain
\[g_{r,k,p}(n)=f_{r,k,p}(n)\ge \binom{n_1}{r}+\dots+\binom{n_k}{r}.\]
The minimum of $\binom{n_1}{r}+\dots+\binom{n_k}{r}$ for $n_1,\dots, n_k\in \mathbb{Z}$ under the condition $n_1+\dots+n_k=n$ is precisely $g_{r,k,p}(n)$ and is achieved if and only if $n_1,\dots,n_k\in \{\lfloor n/k\rfloor, \lceil n/k\rceil\}$. Thus, we can deduce that the vertex set $V(H)$ of $H$ can be partitioned into $k$ cliques of sizes $\lfloor n/k\rfloor$ and $\lceil n/k\rceil$ and that there are no further edges in the hypergraph $H$ besides the edges in those cliques.
\end{proof}

Finally, we prove Theorem \ref{thm:stability}.

\begin{proof}[Proof of Theorem \ref{thm:stability}]
Let $r,k\ge 2$, and let $\nu>0$ such that the statement in Proposition \ref{prop:main} holds. Note that we may assume that $0<\eps<1/2$, and let $\delta=\nu k^{-(r-1)}(1-(1-\eps)^r)/3$. Finally, assume that $p$ is sufficiently large with respect to $r$ and $k$ (in particular, $p\ge r$ and $p\ge k$), and $n$ is sufficiently large with respect to $p$ and $\eps$, such that in particular Theorem \ref{thm:main} and Proposition \ref{prop:main} hold for hypergraphs with at least $n-\lceil \eps n\rceil\ge n/2-1$ vertices. Let $H$ be an $r$-uniform hypergraph on $n$ vertices with at most $(k^{-(r-1)}+\delta)\cdot \binom{n}{r}$ edges such that every set of $kp+1$ vertices of $H$ contains a clique of size $p+1$.

Now, we define a (possibly empty) sequence of vertices $v_1,\dots,v_m$ in $H$ as follows. Given $v_1,\dots,v_i$ (for some $i\ge 0$), we define $v_{i+1}$ to be a vertex of degree at least $(1+\nu) k^{-(r-1)}(n-i)^{r-1}/(r-1)!$ in the hypergraph obtained from $H$ by deleting $v_1,\dots,v_i$. If no such vertex exists, we terminate the sequence $v_1,\dots,v_i$, setting $m=i$.

We claim that we must have $m\le \eps n$. Indeed, suppose that $m>\eps n$, and consider the hypergraph $H'$ obtained from $H$ by deleting $v_1,\dots,v_{\lceil \eps n\rceil}$. By definition of $v_1,\dots,v_{\lceil \eps n\rceil}$, the number of edges in $H'$ is at most
\begin{align*}
|E(H)|-\sum_{i=1}^{\lceil \eps n\rceil}(1+\nu) k^{-(r-1)}\frac{(n-i)^{r-1}}{(r-1)!}&\le (k^{-(r-1)}+\delta)\cdot \binom{n}{r}-(1+\nu) k^{-(r-1)}\sum_{i=1}^{\lceil \eps n\rceil}\binom{n-i}{r-1}\\
&= (k^{-(r-1)}+\delta)\cdot \binom{n}{r}-(1+\nu) k^{-(r-1)}\cdot \Bigg(\binom{n}{r}-\binom{n-\lceil \eps n\rceil}{r}\Bigg)\\
&= (1+\nu) k^{-(r-1)}\cdot \binom{n-\lceil \eps n\rceil}{r}-(\nu k^{-(r-1)}-\delta)\cdot \binom{n}{r}\\
&\le (1+\nu) k^{-(r-1)}\cdot \frac{(1-\eps)^rn^r}{r!}-(\nu k^{-(r-1)}-\delta)\cdot \binom{n}{r}
\end{align*}
On the other hand, $H'$ still satisfies the condition that every set of $kp+1$ vertices contains a clique of size $p+1$, so by Theorem \ref{thm:main} the number of edges in $H'$ must be at least
\[f_{r,k,p}(n-\lceil \eps n\rceil)=g_{r,k,p}(n-\lceil \eps n\rceil)\ge k\cdot \binom{\lfloor (n-\lceil \eps n\rceil)/k\rfloor}{r}\ge (1-\delta) k^{-(r-1)}\cdot \frac{(1-\eps)^rn^r}{r!},\]
where in the last step we used that $n$ is sufficiently large with respect to $p$ and $\eps$ (and hence sufficiently large with respect to $r$, $k$ and $\eps$). Thus, we can conclude
\[(1-\delta) k^{-(r-1)}\cdot \frac{(1-\eps)^rn^r}{r!}\le (1+\nu) k^{-(r-1)}\cdot \frac{(1-\eps)^rn^r}{r!}-(\nu k^{-(r-1)}-\delta)\cdot \binom{n}{r}\]
and hence
\[(\nu k^{-(r-1)}-2\delta)\cdot \frac{n^r}{r!}\le (\nu k^{-(r-1)}-\delta)\cdot \binom{n}{r}\le (\nu+\delta) \cdot k^{-(r-1)}\cdot \frac{(1-\eps)^rn^r}{r!}< \nu k^{-(r-1)}\cdot \frac{(1-\eps)^rn^r}{r!}+\delta \cdot \frac{n^r}{r!}\]
(again using that $n$ is sufficiently large with respect to $r$, $k$ and $\eps$). This implies
\[\nu k^{-(r-1)}\cdot (1-(1-\eps)^r)< 3\delta,\]
contradicting the definition of $\delta$. This contradiction shows that we indeed have $m\le \eps n$.

Now, let $H^*$ be the hypergraph obtained from $H$ by deleting $v_1,\dots,v_m$. Note that by definition of $m$, every vertex in $H^*$ has degree at most $(1+\nu) k^{-(r-1)}(n-m)^{r-1}/(r-1)!$, so $H^*$ satisfies (D) in Definition~\ref{def:properties}. Furthermore, every set of $kp+1$ vertices of $H^*$ contains a clique of size $p+1$, so $H^*$ satisfies (C) in Definition~\ref{def:properties}. Thus, by Proposition \ref{prop:main} (which is applicable as $H^*$ has $n-m\ge n-\lceil \eps n\rceil$ vertices), the vertex set of $H^*$ can be partitioned into $k$ cliques. Letting $Y=\{v_1,\dots,v_m\}$, we have $V(H^*)=V(H)\setminus Y$, so $|Y|\le \eps n$ and $V(H)\setminus Y$ can be partitioned into $k$ cliques.
\end{proof}

\textit{AI statement.} The proof in this paper was found by the authors without using AI, and the authors also wrote the paper without using AI.


\begin{thebibliography}{99}
\bibitem{alon-spencer} N. Alon, and J. H. Spencer, 
\textit{The probabilistic method}, Fourth edition, John Wiley \& Sons, 2016.

\bibitem{fang-et-al} C. Fang, G. Gao, J. Ma, and G. Song, \textit{On local Turán density problems of hypergraphs}, preprint, arXiv:2303.00427.

\bibitem{frankl1984} P. Frankl, \textit{Asymptotic solution of a locally-Turán problem}, Studia Sci. Math. Hungar. \textbf{19} (1984), 253--257.

\bibitem{frankl-huang-rodl} P. Frankl, H. Huang, and V. Rödl, \textit{On local Turán problems}, J. Combin. Theory Ser. A \textbf{177} (2021), Paper No. 105329, 9 pp.

\bibitem{frankl-nie} P. Frankl and J. Nie, \textit{On asymptotic local Turán problems}, Mosc. J. Comb. Number Theory \textbf{12} (2023), 273--286.

\bibitem{sidorenko} A. Sidorenko, \textit{On Turán numbers of the complete 4-graphs}, Discrete Math. \textbf{344} (2021), Paper No.~112544, 11 pp.

\bibitem{frankl-stechkin}
B. S. Stečkin and P. Frankl, \textit{Local Turán property for $k$-graphs}, Mat. Zametki \textbf{29} (1981), 83--94.


\end{thebibliography}
\end{document}